\documentclass[11pt,titlepage]{article}

\usepackage{graphicx,wrapfig,eso-pic,float,epsfig}
\usepackage{amsmath,amssymb,mathrsfs,bm,amsthm}
\usepackage{relsize,mathtools,cancel}
\usepackage{relsize}
\newtheorem*{thrm1}{BRTr}
\newtheorem*{thrm2}{Existence-Theorem}
\newtheorem*{thrm3}{Completeness-Theorem}
\newtheorem*{thrm4}{Order-Relation}
\newtheorem*{cor}{Corollary}
\newtheorem*{definition}{Definition}
\newcommand{\N}{\mathbb{N}}
\newcommand{\W}{\mathbb{W}}
\newcommand{\Z}{\mathbb{Z}}
\newcommand{\Q}{\mathbb{Q}}
\newcommand{\R}{\mathbb{R}}
\newcommand{\mc}{\mathcal}
\newcommand{\mt}{\mathtt}

\begin{document}
\begin{center}
	{\Large \textbf{On the development of \pmb{$\R$} and its completeness axiom}}\\
{Joseph Amal Nathan\\ Defence Institute of Advance Technology, Girinagar, Pune - 411025 India}
\end{center}
\textbf{Abstract:} We demonstrate that the real number can also be successfully defined using the $n$-ary representation. However, this definition leads to two new significant results: (i) an independent proof for the existence of an irrational is not required and (ii) the completeness of $\R$ is easily derivable rather than an axiom. Unexpectedly, we also find that the $n$-ary representation of the terminating-rationals being not-unique is essential and pivotal in defining the real number and its algebra with complete rigour. Finally, by establishing that this $n$-ary development is equivalent to the classical Dedekind-cut and Cauchy-sequence we validate this alternate way of constructing the reals\\


\noindent \textbf{Introduction:} Until today the completeness axiom of $\R$ remains only as a fundamental assertion in real analysis. A major reason for this can be attributed to the conventional definitions and conceptions of irrational numbers. Although defining an irrational number posed a significant challenge in the formulation of real numbers, the two classical methods, Dedekind cuts and Cauchy sequences, successfully established their definition. However, in both classical approaches it is essential to provide an independent proof for the existence of an irrational number even before the irrational itself can be defined. Then following the existential proof, J.W.R. Dedekind characterises an irrational number as a \textit{cut} based on the least upper bound property of $\Q$\cite{EDB}, while A.L. Cauchy describes it as the limit of a \textit{sequence} in $\Q$\cite{EDB}. Consequently, these classical methods present two main challenges: (i) due to the intricate nature of defining irrational numbers neglecting the development of $\R$ can impede the comprehension of calculus, and (ii) the essential requirement for an independent proof for the existence of irrationals makes it impossible to establish the completeness of $\R$. There may be an opportunity to address these challenges if a more natural method for defining real numbers is available. In this regard, representations like decimal expansions could be an appropriate tool. Nevertheless, the current literature on decimal expansions (e.g., \cite{BS,VG}) fails to sufficiently cover even the representation of $\Q$. This highlights the need to investigate the construction of $\R$ through $n$-ary representation, as it provides a more generalised framework.\\

\noindent We first systematically extend the existing $n$-ary representation of integers to rationals using Euclid's Division Lemma. Next, we show that unlike the classical definitions where an independent existential proof of the irrational is required, in the $n$-ary development the irrationals emerge naturally. As an important consequence of the $n$-ary development, we demonstrate that the completeness of $\R$, the fundamental concept required to understand Calculus, {\it is not axiomatic but derivable}. Further, we also illustrate in the $n$-ary development, $\R$ gets defined elegantly, validating the algebra is a simple task and proving the order relation becomes straightforward. Remarkably, all this becomes conceivable only because of the non-unique $n$-ary representation for terminating-rationals. This approach may not have the far reaching consequences of the classical definitions, but as it is based only on high school algebra, it can serve as an effective foundation for exploring the classical developments.

\noindent \textbf{Representing a rational:} We begin with the development of $\R_{\geq 0}$ and later define negative real numbers to construct $\R$. Given any integer $n \geq 2$ as {\it base} and integers $0$ to $n-1$ as {\it digits}, the Basis Representation Theorem for integers{\bf(BRTi)}\cite{GEA} states: {\it For every integer $M \in \W$ there exists a unique $n \text{-} \mathrm{ary}$ representation}
\begin{equation}
	M = p_jn^j+p_{j-1}n^{j-1} + \cdots + p_1n + p_0,~0 \leq p_0,p_1, \cdots, p_j \leq n-1.\label{inary}
\end{equation}
Then using the Euclid's Division Lemma\cite{NZM}(or Division Algorithm): {\it For $a \in \W$ and $b \in \N$ there exists an unique pair $q,r \in \W$ such that}
\begin{equation}\label{da}
	a=q b+ r,~~~0 \leq r < b,
\end{equation}
we prove, for the same base $n$ and digits 0 to $n-1$, the following Basis Representation Theorem for rationals{\bf(BRTr)}. Any two $n$-ary representations will be referred to as \textbf{\textit{indistinct}} if it can be demonstrated that they are equal to one another.
\begin{thrm1}\label{BRTr}
	For every non-integer rational $c/d \in \Q_{\geq 0}$ there exists a $n \text{-} \mathrm{ary}$ representation
	\begin{equation}\label{rnary}
		\frac{c}{d}=q_0 \!+\! \frac{q_1}{n} \!+\! \cdots \!+\! \frac{q_i}{n^i} \!+\! \cdots \!+\! \frac{q_j }{n^j} \!+\! \frac{q_{j + 1}}{n^{j + 1}} \!+\! \cdots,
	\end{equation}
	with $q_0,i \in \W$ and a $j > i$ such that for all $k \in \N$ and $m \geq i,~0 \leq q_k \leq n-1$ and $q_{m + j - i}=q_m$. The $n \text{-} \mathrm{ary}$ representation is unique if $d$ has a prime factor different from that of $n$, otherwise there exists two indistinct $n \text{-} \mathrm{ary}$ representations for $c/d$.
\end{thrm1}
\begin{proof} With $c \in \W$ and $d \in \N$ from \eqref{da} we have $q_0, r_0 \in \W$ such that
	\[c=q_0 d + r_0,~~~0 \leq r_0 < d.\]
	For the first iteration, multiplying the above equation by $n$ gives $nc=nq_0 d + nr_0$. Since $n r_0 \in \W$ and $d \in \N$ again from \eqref{da} we have $q_1,r_1$ and $n r_0=q_1 d + r_1,~0 \leq r_1 < d$ which when substituted for $nr_0$ gives $n c =  n q_0 d + q_1 d + r_1$. Then continuing, we get after the $s\textsuperscript{th}$ iteration 
	\begin{equation} \label{rda}
		n^s c \!=\! (n^s q_0 \!+\! n^{s - 1} q_1 \!+\! \cdots \!+\! n q_{s - 1} \!+\! q_s) d + r_s,
	\end{equation}
	where for $1 \!\leq\! k \!\leq\! s,~0 \!\leq\! r_k\!<\!d$ and $n r_{k - 1}\!=\!q_k d + r_k$. Dividing the above equation by $n^s d$ gives
	\begin{equation} \label{r-v}
		\frac{c}{d} \!=\! q_0 \!+\! \frac{q_1}{n} \!+\! \cdots \!+\! \frac{q_s}{n^s} \!+\! \frac{r_s}{d \!\cdot\! n^s}.
	\end{equation}
	For $k \!\geq\! 1$ from $0 \!\leq\! n r_{k - 1} \!<\! n d$, we get $0 \leq q_k d + r_k < n d \Rightarrow 0 \leq q_k \leq n-1$, hence $q_k$'s are digits of base $n$. A maximum of $d$ remainders implies there exists a $j \leq d+1$ such that for some $i < j,~r_j=r_i$. Then $r_{j+1}=r_{i+1},\cdots,~r_{j+(j-i)}=r_i,\cdots$. Since from \eqref{da} all pairs $(q_0,r_0), \ldots , (q_i,r_i), \ldots,(q_j,r_j)$ are unique, when remainders repeat quotients also repeat. Then as iterations continue all digits starting from $q_i$ recur with periodicity $j \!-\! i$, i.e., for all $m \geq i$ we have $r_{m + j - i}=r_m \Rightarrow q_{m + j - i}=q_m$. Let
	\begin{equation}\label{rhat}
		\widehat{r}= \frac{q_{i + 1}}{n^{i + 1}} + \frac{q_{i + 2}}{n^{i + 2}}+ \cdots + \frac{q_{j - 1}}{n^{j - 1}} + \frac{q_j}{n^j}.
	\end{equation}
	With $i<j$, from \eqref{r-v} we have for the $i\textsuperscript{th}$ and $j\textsuperscript{th}$ iteration
	\begin{align}
		\nonumber \frac{c}{d} &\!=\! q_0 \!+\! \frac{q_1}{n} \!+\! \cdots \!+\! \frac{q_i}{n^i} \!+\! \frac{r_i}{d \!\cdot\! n^i} \hbox{~~and~~}\\
		\frac{c}{d} &\!=\! q_0 \!+\! \frac{q_1}{n} \!+\! \cdots \!+\! \frac{q_i}{n^i} \!+\! \frac{q_{i + 1}}{n^{i + 1}} \!+\! \cdots \!+\! \frac{q_j}{n^j} \!+\! \frac{r_j}{d \!\cdot\! n^j} \!=\! q_0 \!+\! \frac{q_1}{n} \!+\! \cdots \!+\! \frac{q_i}{n^i} \!+\! \widehat{r} \!+\! \frac{r_j}{d \!\cdot\! n^j}, \label{ij}
	\end{align}
	respectively. Since $r_j\!=\!r_i$, equating the above equations and dividing by $n^{j - i}$ gives
	\[\frac{1}{n^{j - i}} \left(\frac{r_j}{d \!\cdot\! n^i}\right) \!=\! \frac{1}{n^{j - i}} \left(\widehat{r} \!+\! \frac{r_j}{d \!\cdot\! n^j} \right) \Rightarrow \frac{r_j}{d \!\cdot\! n^j}= \frac{\widehat{r}}{n^{j - i}}+ \frac{1}{n^{j - i}} \!\cdot\! \frac{r_j}{d \!\cdot\! n^j}.\]
	Using the above expression repeatedly in \eqref{ij} we get
	\begin{equation}\label{pr}
		\frac{c}{d}	\!=\! q_0 \!+\! \frac{q_1}{n} \!+\! \cdots \!+\! \frac{q_i}{n^i} \!+\! \widehat{r} \!+\! \dfrac{\widehat{r}}{n^{(j - i)}} \!+\! \dfrac{\widehat{r}}{n^{2 \cdot {(j - i)}}} \!+\! \dfrac{\widehat{r}}{n^{3 \cdot {(j - i)}}} \!+\! \cdots.
	\end{equation}
	Substituting for $\widehat r$ from \eqref{rhat} in the above expression gives the $n$-ary representation \eqref{rnary}. 	If $d$ has only prime factors of $n$, then there exists a least positive integer $l$ such that $d \mid n^l$. But from \eqref{rda}
	\[n^l c \!=\! (n^l q_0 \!+\! n^{l - 1} q_1 \!+\! \cdots \!+\! n q_{l - 1} \!+\! q_l) d + r_l \Rightarrow d \mid r_l \Rightarrow r_l=0.\] 
	For such numbers known as ``{\it terminating-rationals}", where $r_l=0$ implies $q_{l + 1}\!=\!r_{l + 1}\!=\!0$, $j\!=\!l+1$ and $\widehat{r}\!=\!0/n^{l + 1}$, the iterations can either be stopped or continued with recurring digit $0$ and periodicity 1. Putting these conditions for the terminating-rational in \eqref{pr} and using the geometric series\cite{AW} $1 = (n-1)\left[ 1/n+1/n^2+1/n^3+\cdots \right]$, gives the two indistinct $n$-ary representations for the terminating-rational,
	\begin{equation}\label{tr} 
		\sum_{k=0}^{l} \frac{q_k}{n^k} + \!\!\!\sum_{k=l + 1}^{\infty} \! \frac{0}{n^k} = \!\sum_{k=0}^{l-1} \frac{q_k}{n^k} + \frac{q_l-1}{n^l} +  \frac{1}{n^i} = \!\sum_{k=0}^{l-1} \frac{q_k}{n^k} + \frac{q_l-1}{n^i} + \!\!\!\sum_{k=l + 1}^{\infty} \! \frac{n-1}{n^k},
	\end{equation}
	This proves all rationals except the positive terminating-rationals have a unique $n$-ary representation.
\end{proof}
\noindent Then, expressing the integer $q_0$ in $n$-ary representation using {\bf BRTi} like in \eqref{inary}, will complete the systematic way of developing a $n$-ary representation for $\Q_{\geq 0}$. In \eqref{pr}, $q_0$ known as the integer-part is called \textit{Characteristic} and the rest known as the fractional-part is called \textit{Mantissa}. Since recurrence starts in the sequence of digits $\{q_i\}_{i \geq 1}$, the mantissa is periodic if $i=1$ and eventually-periodic if $i >1$.
\begin{cor}\label{L1}
	The $n \text{-} \mathrm{ary}$ representation is a rational number iff the sequence of the digits of the mantissa is either periodic or eventually-periodic.
\end{cor}
\begin{proof} From {\bf BRTr} we have any non-integer rational $c/d \in \Q_{\geq 0}$ has a $n$-ary representation whose mantissa is either periodic or eventually-periodic. Then summing up \eqref{pr} using the geometric series sum\cite{AW} leads to
	\[\frac{c}{d}\!=\! q_0 \!+\! \cdots \!+\! \frac{q_i}{n^i} \!+\! \widehat{r} \!+\! \frac{\widehat{r}}{n^{(j - i)}} \!+\! \frac{\widehat{r}}{n^{2 \cdot {(j - i)}}} \!+\! \cdots \!=\! q_0 \!+\! \cdots \!+\! \frac{q_i}{n^i} \!+\! \frac{\widehat{r}n^{(j - i)}}{n^{(j - i)}-1}. \qedhere\]
\end{proof}
 \noindent We now define the following format for a $n$-ary representation with the symbol `:' to differentiate the mantissa from the characteristic,
 \begin{equation}\label{sf}
 	q_0 \!+\! \frac{q_1}{n} \!+\! \cdots \!+\! \frac{q_k}{n^k} \!+\! \frac{q_{k + 1}}{n^{k + 1}} \!+\! \cdots \overset{\underset{\mathrm{def}}{}}{=} q_0:q_1 |\cdots |q_k |q_{k + 1}|\cdots.
 \end{equation}
 In above format, the two indistinct $n$-ary representations of the terminating-rational given in \eqref{tr} are
 \begin{equation}\label{sftr}
 	q_0:q_1 |\cdots |q_{l - 1}|q_l |0|0| \cdots=q_0:q_1 | \cdots |q_{l - 1}|q_l-1 |n-1|n-1|\cdots.
 \end{equation}

\noindent \textbf{Mantissa of the $\pmb{n}$-ary representation:} Consider the sequence of digits of only the characteristic in any $n$-ary representation i.e., of only the integer $q_0$. Irrespective of whether the digits appear in any pattern or randomly in the sequence of digits, the characteristic $q_0$ will always represent an integer. Next, consider only the mantissa of any $n$-ary representation. We have that the sequence of digits in the mantissa can be either periodic or eventually-periodic. But the form of the $n$-ary representation naturally suggests for the mantissa an alternate and also the only last possibility. Which is ``{\it the digits in the sequence of the mantissa can appear randomly}". Remarkably, this alternate possibility shows the existence of a different kind of number. We will also see that, this being the only possibility naturally shows ``{\it the completeness of} $\R$". Hence the mantissa of a number given by \eqref{sf} {\it at most} has two possibilities, it is either non-terminating:periodic/eventually-periodic (labelled as $p\!:\!n$-ary representation); or non-terminating:random (labelled as $r\!:\!n$-ary representation).\\

\noindent \textbf{Irrational Numbers:} Now, the existence of numbers that do not belong to $\Q_{\geq 0}$ can be easily shown as a natural consequence of the $n$-ary representation.
\begin{thrm2}
	Let the following be a $r\!:\!n$-ary representation
	\begin{equation} \label{ir}
		\mc{I}=\mt{q}_0:\mt{q}_1  |\cdots |\mt{q}_k |\cdots,~~\mt{q}_0 \in \W ~~with~~ 0 \leq \mt{q}_1,\cdots, \mt{q}_k, \cdots \leq n-1,
	\end{equation}
	then $\mc{I}$ exists and $\mc{I} \notin \Q$.
\end{thrm2}
\begin{proof}
	For any $t \in \N$, let $\mc{U}_t$ be such that in the above expression of $\mc{I}$ for all $s > t$ put $\mt{q}_s=0$. Similarly, let $\mc{O}_t$ be such that in the above expression of $\mc{I}$ for all $s > t$ put $\mt{q}_s=n-1$. This means that from the above Corollary, for any $t \in \N$
	\begin{equation} \label{re}
		\mc{U}_t \!=\! \mt{q}_0 \!:\! \mt{q}_1| \!\cdots\! |\mt{q}_t|0|0| \!\cdots \hbox{~and~~} \mc{O}_t \!=\! \mt{q}_0 \!:\! \mt{q}_1| \!\cdots\!  |\mt{q}_t|n-1|n-1| \!\cdots,
	\end{equation}
	are rationals and from the order relation of rationals\cite{EDB} we have $\mc{U}_t < \mc{O}_t$, $\mc{U}_t \leq \mc{U}_{t+1}$ and $\mc{O}_{t+1} \leq \mc{O}_t$. Then, as $t \!\rightarrow\! \infty$ since $\mc{U}_t,~\mc{O}_t \!\rightarrow\! \mc{I}$ we get
	\begin{equation}\label{cs}
		\mc{U}_t \leq \mc{U}_{t + 1} \leq \mc{U}_{t + 2} \cdots \leq \mc{I} \leq \cdots
		\leq \mc{O}_{t + 2} \leq \mc{O}_{t + 1} \leq \mc{O}_t,
	\end{equation}
	implying that $\mc{I}$ lies between two rationals, proving its existence. Also from the above Corollary, we have that if the sequence of digits of the mantissa is either periodic/eventually-periodic, then the $n$-ary representation is a rational number. This implies that in the infinite sequence of digits of the mantissa, when the digits appear non-periodically i.e., randomly, the $r\!:\!n$-ary representation cannot be a rational number, hence $\mc{I} \notin \Q$.
\end{proof}
\noindent As $\mc{U}_t$ and $\mc{O}_t$ from \eqref{re} are rationals we call them as rational-estimates of $\mc{I}$. From \eqref{cs} we have that the non-decreasing sequence $\{\mc{U}_t \}$ approaches $\mc{I}$ from below and the non-increasing sequence $\{\mc{O}_t \}$ approaches $\mc{I}$ from above. Then, we see that while $\mc{U}_t$'s are underestimates of $\mc{I}$, $\mc{O}_t$'s are overestimates of $\mc{I}$. Also, both sequences $\{\mc{U}_t \}$ and $\{\mc{O}_t \}$ uniquely defines the $n$-ary representation of $\mc{I}$ given in \eqref{ir}.\\

\noindent \textbf{Real Numbers:} Since a $r\!:\!n$-ary representation denotes a number that is not rational, it is classified as an \textit{irrational} number. Consequently, the generation of a non-periodic mantissa can serve as both an existential and a constructive proof of an irrational number. Such generated irrationals reveal the defects/gaps in $\Q_{\geq 0}$, similar to how the positive non-integer irreducible-rationals were for $\W$. Following this, exactly like the formation of $\Q_{\geq 0}$ by including the positive non-integer irreducible-rationals in $\W$, we construct the set $\R_{\geq 0}$ by incorporating the positive irrationals into $\Q_{\geq 0}$. Hence, to establish the algebra on irrationals the only feasible method is to exclusively utilise the properties of the rational numbers and extend it to the irrationals.\\
\textbf{\textit{Negative reals}:} Using the two indistinct $n$-ary representations of the terminating-rationals we will derive an inequality essential for defining negative real numbers and subsequently the algebra on $\R_{\geq 0}$. Let $\sigma_t=1/n^t$ and consider the irrational number $\mc{I}$ from \eqref{ir} then we have
\[\mc{O}_t-\mc{U}_t=  0 \!:\! \overline{0|0| \cdots |0|}^{^{\hspace{-12mm}t ~\hbox{\scriptsize{times}}}} \hspace{4mm}n-1|n-1| \!\cdots = \sigma_t\]
Since from \eqref{cs} we have $\mc{U}_t \leq \mc{I} \leq \mc{O}_t$, using the above we get
\begin{equation}\label{ine}
	\begin{gathered}
		\mc{U}_t \leq \mc{I} \Rightarrow \mc{O}_t - \sigma_t \leq \mc{I} \Rightarrow -\sigma_t \leq \mc{I}-\mc{O}_t,\\
		\mc{I} \leq \mc{O}_t\Rightarrow \mc{I} \leq \mc{U}_t + \sigma_t \Rightarrow \mc{I} - \mc{U}_t \leq  \sigma_t,\\
		\Rightarrow -\sigma_t \leq \mc{I}+(-\mc{O}_t) \leq \mc{I}+(-\mc{U}_t) \leq \sigma_t.
	\end{gathered}
\end{equation}
As $t \rightarrow \infty$, the extreme LHS approaches zero from below and the extreme RHS approaches zero from above indicating $\mc{I}+(-\mc{I})=0$. This implies that for every $\mc{I} \in \R_{\geq 0}$, `$-\mc{I}$' will serve as the additive inverse. If $\R_{< 0}$ denotes the collection of all the additive inverses for $\R_{\geq 0}$, then $\R$ can be constructed by the union of $\R_{\geq 0}$ and $\R_{< 0}$, with elements of $\R$ called as real numbers. Since form \eqref{sf} can represent both rational and irrational numbers,
\begin{definition} A real number is defined either as a $p\!:\!n$-ary representation or as a $r\!:\!n$-ary representation
	\begin{equation}\label{gf}
		\pm \mt{q}_0:\mt{q}_1 |\cdots|\mt{q}_k|\cdots,~~\mt{q}_0 \in \W ~~\hbox{and}~~ 0 \leq \mt{q}_1, \cdots,\mt{q}_k,\cdots \leq n-1.
	\end{equation}
\end{definition} 
\noindent With the sign indicating that the representation can be a positive real from $\R_{\geq 0}$ or a negative real from $\R_{< 0}$. The collection of all such possible distinct positive and negative $p\!:\!n$-ary and $r\!:\!n$-ary representations completes the construction of $\R$.\\

\noindent \textbf{Completeness of $\pmb{\R}$:} The ``Completeness Axiom of $\R$" which is stated using either the `Least Upper Bound' or the `Convergence' property, when re-stated through the $n$-ary representation is not axiomatic but derivable. The set $\R$ which is Dedekind-complete or Cauchy-complete signifies that there are no gaps within $\R$, illustrating that numbers are classified as either rational or irrational. This implies that the completeness axiom of reals asserts the non-existence of any category of numbers that is neither rational nor irrational. We note that while the set of all the $p\!:\!n$-ary representations is the set of rationals, and the set of all the $r\!:\!n$-ary representations is the set of irrationals. The fact that there does not exist a third way of constructing the mantissa in the $n$-ary representation indicates that only rational and irrational numbers exists. Given that $\R$ is the union of all the $p\!:\!n$-ary and $r\!:\!n$-ary representations, it follows that the set $\R$ will not contain any gaps, thus establishing it as a complete set. Therefore the completeness axiom can be re-stated in the following way as a theorem.
\begin{thrm3}
	A set $S$ of numbers is complete if for any base all $p\!:\!n$-ary and $r\!:\!n$-ary representations are elements of $S$.
\end{thrm3}
\begin{proof}
	The set of all $p\!:\!n$-ary representations will be the set of rationals, and the set of all $r\!:\!n$-ary representations will be the set of irrationals. Since the $p\!:\!n$-ary and $r\!:\!n$-ary representations are the only two possibilities, we have that a number is either a rational or an irrational. The absence of any other way of constructing the mantissa in the $n$-ary representation establishes that there does not exist numbers that are neither rational nor irrational. This implies $S$ will not have any gaps or the elements of $S$ will fill the number line without any gaps, thus making $S$ a complete set.
\end{proof}
\noindent \textbf{Algebra on $\pmb{\R_{\geq 0}}$:} Consider irrationals $\mc{I}1$ and $\mc{I}2$, we first show that the binary-operations performed with $\mc{I}1$ and $\mc{I}2$, is equivalent to performing the same binary-operation with their corresponding rational-estimates. We then demonstrate as the rational-estimates improves, the error in estimating the actual value with their corresponding rational-estimates tends to zero. As a consequence, all binary-operations defined on the rationals becomes valid for the irrationals.

\noindent Let $\mc{U}1_t, \mc{O}1_t$ and $\mc{U}2_t, \mc{O}2_t$ be the rational-estimates of $\mc{I}1$ and $\mc{I}2$ respectively as represented by \eqref{re}. Then from \eqref{ine}
\begin{align}
	&\mc{I}1-\mc{U}1_t \leq \sigma_t,\label{r1u}\\
	&\mc{O}1_t-\mc{I}1 \leq \sigma_t,\label{r1o}\\
	&\mc{I}2-\mc{U}2_t \leq \sigma_t,\label{r2u}\\
	&\mc{O}2_t-\mc{I}2 \leq \sigma_t.\label{r2o}   
\end{align}
\textbf{\textit{Addition and Subtraction}:} Adding and subtracting the LHS of \eqref{r1u} \& \eqref{r2u} but adding the RHS of \eqref{r1u} \& \eqref{r2u}, similarly adding and subtracting the LHS of \eqref{r1o} \& \eqref{r2o} but adding the RHS of \eqref{r1o} \& \eqref{r2o} preserves the inequalities and gives
\begin{align*}
	&|\mc{I}1 \pm \mc{I}2|- |\mc{U}1_t \pm \mc{U}2_t| \leq 2 \sigma_t \hbox{~~and~~}  -2 \sigma_t \leq |\mc{I}1 \pm \mc{I}2| - |\mc{O}1_t \pm \mc{O}2_t|,\\
	\Rightarrow & - 2 \sigma_t \leq \left\{|\mc{I}1 \pm \mc{I}2|-|\mc{O}1_t \pm \mc{O}2_t|\right\} \leq \left\{|\mc{I}1 \pm \mc{I}2|-|\mc{U}1_t \pm \mc{U}2_t|\right\} \leq 2 \sigma_t.
\end{align*}
As $t \rightarrow \infty$, error in estimating $|\mc{I}1 \pm \mc{I}2|$ tends to zero, defining addition and subtraction.\\
\textbf{\textit{Multiplication}:} From \eqref{r1u}, \eqref{r1o}, \eqref{r2u}, \eqref{r2o} we have
\begin{align}
	&\mc{I}1 \leq \mc{U}1_t + \sigma_t,\label{r1us}\\
	&\mc{I}1 \geq  \mc{O}1_t - \sigma_t,\label{r1os}\\
	&\mc{I}2 \leq \mc{U}2_t +\sigma_t,\label{r2us}\\
	&\mc{I}2 \geq \mc{O}2_t - \sigma_t.\label{r2os}   
\end{align}
Multiplying \eqref{r1us} \& \eqref{r2us} and similarly multiplying \eqref{r1os} \& \eqref{r2os} gives
\begin{align}
	\begin{split}\label{mp}
		\mc{I}1 \mc{I}2 - \mc{U}1_t \, \mc{U}2_t& \leq  \sigma_t \, \mc{U}1_t + \sigma_t \, \mc{U}2_t  + \sigma_t^2,~~~~~~~~~~~~~~\\
		- \sigma_t \mc{O}1_t - \sigma_t \mc{O}2_t + \sigma_t^2 &\leq \mc{I}1 \mc{I}2-\mc{O}1_t \mc{O}2_t,~~~~~~~~~~~~~~
	\end{split}\\
	\nonumber \Rightarrow - \sigma_t [\mc{O}1_t + \mc{O}2_t - \sigma_t] \leq ~~~~~~~~~~&\\
	\nonumber \left\{\mc{I}1 \mc{I}2-\mc{O}1_t \mc{O}2_t \right\}& \leq \left\{\mc{I}1 \mc{I}2-\mc{U}1_t \, \mc{U}2_t\right\}\\
	\nonumber &~~~~~~~~~~~~~~~\leq \sigma_t [\mc{U}1_t + \mc{U}2_t + \sigma_t].
\end{align}
As $t \rightarrow \infty$, error in estimating $\mc{I}1 \mc{I}2$ tends to zero, defining multiplication.\\
\textbf{\textit{Division}:} From \eqref{ine} we get
\[\frac{\mc{U}_t}{\mc{O}_t} \leq \frac{\mc{I}}{\mc{O}_t} \leq 1 \hbox{~~and~~} 1 \leq \frac{\mc{I}}{\mc{U}_t} \leq \frac{\mc{O}_t}{\mc{U}_t}.\]
As $t \rightarrow \infty$, $\mc{U}_t,~\mc{O}_t \rightarrow \mc{I} \Rightarrow \mc{U}_t/\mc{O}_t,~\mc{O}_t/\mc{U}_t \rightarrow 1$, the above
inequality implies that $1/\mc{I}$ is the multiplicative inverse of $\mc{I}$. Since $\mc{I}$ is irrational we have $1/\mc{I}$ is also irrational otherwise $1/\mc{I}=a/b$, where $a$ and $b$ are integers will imply that $b/a=\mc{I}$ a contradiction. Then division of $\mc{I}1$ by  $\mc{I}2$ can be defined as the multiplication of $\mc{I}1$ with the multiplicative inverse of $\mc{I}2$. As $1/\mc{I}2$ is irrational we can define their corresponding rational-estimates which will be precisely $1/\mc{U}2_t$ and $1/\mc{O}2_t$ satisfying
\begin{align}
	&\frac{1}{\mc{I}2}-\frac{1}{\mc{U}2_t} \leq \sigma_t \Rightarrow \frac{1}{\mc{I}2} \leq \frac{1}{\mc{U}2_t} + \sigma_t,\label{ir2u}\\
	&\frac{1}{\mc{O}2_t}-\frac{1}{\mc{I}2} \leq \sigma_t \Rightarrow \frac{1}{\mc{I}2} \geq \frac{1}{\mc{O}2_t}-\sigma_t.\label{ir2o}
\end{align}
Then multiplying \eqref{r1us} \& \eqref{ir2u} and similarly multiplying \eqref{r1os} \& \eqref{ir2o} gives
\begin{align*}
	\frac{\mc{I}1}{\mc{I}2} -\frac{\mc{U}1_t}{\mc{U}2_t} \leq  \sigma_t \, \mc{U}1_t + \frac{\sigma_t}{\mc{U}2_t} + \sigma_t^2 \hbox{~~and~}&- \sigma_t \mc{O}1_t - \frac{\sigma_t}{\mc{O}2_t} + \sigma_t^2 \leq \frac{\mc{I}1}{\mc{I}2} - \frac{\mc{O}1_t}{\mc{O}2_t},\\
	\Rightarrow - \sigma_t \left[\mc{O}1_t + \frac{1}{\mc{O}2_t} - \sigma_t\right] \leq~~~~~~~~~~\\ \left\{\frac{\mc{I}1}{\mc{I}2} - \frac{\mc{O}1_t}{\mc{O}2_t}\right\} &\leq \left\{\frac{\mc{I}1}{\mc{I}2} -\frac{\mc{U}1_t}{\mc{U}2_t}\right\}\\
	&~~~~~~~~~~~~~~~\leq \sigma_t \left[\mc{U}1_t + \frac{1}{\mc{U}2_t} + \sigma_t \right].
\end{align*}
As $t \rightarrow \infty$, error in estimating $\mc{I}1/\mc{I}2$ tends to zero, defining division.\\
\textbf{\textit{Distributive}:} Rewriting \eqref{mp} we have
\begin{align}
	&\mc{I}1 \mc{I}2 - \mc{U}1_t \, \mc{U}2_t \leq \sigma_t [\mc{U}1_t + \mc{U}2_t + \sigma_t],\label{dpU1}\\
	&\mc{O}1_t \mc{O}2_t - \mc{I}1 \mc{I}2 \leq \sigma_t [\mc{O}1_t + \mc{O}2_t - \sigma_t]. \label{dpO1}
\end{align}
Let $\mc{I}3 < \mc{I}2$ be an irrational with rational-estimates $\mc{U}3_t,~\mc{O}3_t$. In the above inequalities replacing $\mc{I}2$ by $(\mc{I}2 \pm \mc{I}3)$ implies replacing $\mc{U}2_t$ and $\mc{O}2_t$ by $(\mc{U}2_t \pm \mc{U}3_t)$ and $(\mc{O}2_t \pm \mc{O}3_t)$ respectively. Then, from the above inequalities we get
\begin{align}
	\mc{I}1 [\mc{I}2 \pm \mc{I}3]-\mc{U}1_t [\mc{U}2_t \pm \mc{U}3_t] &\leq \sigma_t [\mc{U}1_t+\mc{U}2_t \pm \mc{U}3_t+ \sigma_t], \label{dpU2}\\
	\mc{O}1_t [\mc{O}2_t \pm \mc{O}3_t]-\mc{I}1 [\mc{I}2 \pm \mc{I}3] &\leq \sigma_t [\mc{O}1_t+\mc{O}2_t \pm \mc{O}3_t- \sigma_t], \label{dpO2}\\
	\mc{I}1 \mc{I}3 - \mc{U}1_t \mc{U}3_t &\leq \sigma_t [\mc{U}1_t + \mc{U}3_t + \sigma_t],\label{dpU3}\\
	\mc{O}1_t \mc{O}3_t - \mc{I}1 \mc{I}3 &\leq \sigma_t [\mc{O}1_t + \mc{O}3_t - \sigma_t]. \label{dpO3}
\end{align}
Adding and subtracting the LHS of \eqref{dpU1} \& \eqref{dpU3} but adding the RHS of \eqref{dpU1} \& \eqref{dpU3} and similarly adding and subtracting the LHS of \eqref{dpO1} \& \eqref{dpO3} but adding the RHS of \eqref{dpO1} \& \eqref{dpO3} preserves the inequality and we get
\begin{align} 
	\mc{I}1 \mc{I}2 - \mc{U}1_t \, \mc{U}2_t \pm \mc{I}1 \mc{I}3 \mp \mc{U}1_t \, \mc{U}3_t &\leq \sigma_t [2 \, \mc{U}1_t + \mc{U}2_t + \mc{U}3_t+ 2\sigma_t],\label{dpU4}\\
	\mc{O}1_t \mc{O}2_t - \mc{I}1 \mc{I}2 \pm \mc{O}1_t \mc{O}3_t \mp \mc{I}1 \mc{I}3 &\leq \sigma_t [2\mc{O}1_t + \mc{O}2_t + \mc{O}3_t - 2\sigma_t].\label{dpO4}
\end{align}
Finally subtracting the LHS of \eqref{dpU2} \& \eqref{dpU4} but adding the RHS of \eqref{dpU2} \& \eqref{dpU4} and similarly subtracting the LHS of \eqref{dpO2} \& \eqref{dpO4} but adding the RHS of \eqref{dpO2} \& \eqref{dpO4} preserves the inequality and gives
\begin{align*}
	\mc{I}1 [\mc{I}2 \pm \mc{I}3] - [\mc{I}1 \mc{I}2 \pm  \mc{I}1 \mc{I}3] &\leq \sigma_t [3 \, \mc{U}1_t + 2 \, \mc{U}2_t + \mc{U}3_t \pm \mc{U}3_t + 3\sigma_t],\\
	-\sigma_t [3\mc{O}1_t + 2\mc{O}2_t + \mc{O}3_t \pm \mc{O}3_t - 3\sigma_t] &\leq \mc{I}1 [\mc{I}2 \pm \mc{I}3] - [\mc{I}1 \mc{I}2 \pm  \mc{I}1 \mc{I}3],\\
	\Rightarrow -\sigma_t [3\mc{O}1_t + 2\mc{O}2_t + \mc{O}3_t \pm \mc{O}3_t &- 3\sigma_t]\\ 
	\leq \left\{ \right.\mc{I}1 [\mc{I}2 \pm \mc{I}3] &- [\mc{I}1 \mc{I}2 \pm  \mc{I}1 \mc{I}3] \left. \right\} \leq \\ 
	\sigma_t &[3 \, \mc{U}1_t + 2 \, \mc{U}2_t + \mc{U}3_t \pm \mc{U}3_t + 3\sigma_t].
\end{align*}
In the above inequality as $t \rightarrow \infty$, the extreme LHS approaches zero from below and the extreme RHS approaches zero from above, whereas $\mc{I}1 [\mc{I}2 \pm \mc{I}3] - [\mc{I}1 \mc{I}2 \pm  \mc{I}1 \mc{I}3]$ is independent of the limit implying
\[\mc{I}1 [\mc{I}2 \pm \mc{I}3] - [\mc{I}1 \mc{I}2 \pm  \mc{I}1 \mc{I}3]=0,\]
always. This illustrates that the distributive property is valid on the irrationals inherently once the addition, subtraction and multiplication are defined on them. The validity of the distributive property further demonstrates that the irrationals also adhere to the same sign convention as the rationals. Then through a similar exercise the algebra can be easily established on $\R$.\\

\noindent \textbf{Order Relation of the $\pmb{n}$-ary representations:} The significance of the two indistinct $n$-ary representations of terminating-rationals will be once again evident when it enables a straightforward proof of the order relation in the $n$-ary representations. Then by integrating the order relation with the completeness, one can establish that $\R$ is a complete ordered field. For a real number in the $n$-ary representation, let $r \in \Z$ be the largest power index of $n$ for which the digit $q_r$ is positive, then we define the following generalised format 
\[\sum_{i=r}^{-\infty} \mt{q}_i n^i \overset{\underset{\mathrm{def}}{}}{=} (\mt{q}_r)_r|\mt{q}_{r-1} |\mt{q}_{r-2}|\cdots,~ \mt{q}_r \geq 1.\]
In the above format the two indistinct $n$-ary representations of a terminating-rational will be
\begin{equation}\label{gfin}
	(\mt{q}_r)_r|\mt{q}_{r-1} |\cdots |\mt{q}_s |0|0|\cdots = (\mt{q}_r)_r|\mt{q}_{r-1} |\cdots |\mt{q}_s-1 |n-1|n-1|\cdots,~r \geq s \hbox{~and~} \mt{q}_r,\mt{q}_s \geq 1.
\end{equation}
\begin{thrm4}
	Let $\mt{U}=(\mt{u}_r)_r|\mt{u}_{r-1} |\cdots$ and $\mt{V}=(\mt{v}_s)_s|\mt{v}_{s-1} |\cdots$ be $n \text{-} \mathrm{ary}$ representations such that $r \geq s$ and $\mt{U} \neq \mt{V}$. For $r=s$, $\mt{U} \lessgtr \mt{V}$ if for some largest integer $t \leq r$, $\mt{u}_t \lessgtr \mt{v}_t$ else $r>s \Rightarrow \mt{U} > \mt{V}$.
\end{thrm4}
\begin{proof}
	Let $r=s$ and for some largest integer $t \leq r$, $\mt{u}_t > \mt{v}_t$. Consequently $\mt{u}_r = \mt{v}_r,~\mt{u}_{r-1} = \mt{v}_{r-1},\cdots,\mt{u}_{t+1} = \mt{v}_{t+1}$, $\mt{u}_t \geq \mt{v}_t + 1$ and we have,
	\[\mt{U} - \mt{V} = (\mt{u}_t \!-\! 1 \!-\! \mt{v}_t)_t|(n \!-\! 1) \!+\! \mt{u}_{t-1} \!-\! \mt{v}_{t-1}
	|(n \!-\! 1) \!+\! \mt{u}_{t-2} \!-\! \mt{v}_{t-2}| \cdots |(n \!-\! 1) \!+\! \mt{u}_k \!-\! \mt{v}_k| \cdots.\]
	Each term in the above expression is non-negative, then $\mt{U} - \mt{V}=0$ will hold true only if each term is identically zero. This leads to the conditions $\mt{u}_t = \mt{v}_t + 1$ and for all $i < t$, since $0 \leq \mt{u}_i,~\mt{v}_i \leq n-1$ we get $\mt{u}_i = 0$ and $\mt{v}_i = n-1$. Thus we have  
	\[\mt{U}=(\mt{u}_r)_r|\mt{u}_{r-1} |\cdots |\mt{u}_t|0|0|\cdots \hbox{~~and~~} \mt{V}=(\mt{u}_r)_r|\mt{u}_{r-1} |\cdots |\mt{u}_t -1 |n-1|n-1|\cdots,\]
	which from \eqref{gfin} demonstrates $\mt{U} = \mt{V}$, a contradiction. This indicates that even if $\mt{u}_t = \mt{v}_t \!+\! 1$ there exists a $k < t$ such that $(n \!-\! 1) \!+\! \mt{u}_k \!-\! \mt{v}_k \geq 1$ hence $\mt{U} - \mt{V} \geq n^k$ implying $\mt{U} > \mt{V}$. In the same way the order relation $\mt{U} < \mt{V}$ can be established if for some largest integer $t \leq r$, $\mt{u}_t < \mt{v}_t$. Now for $r>s$ we have
	\[\mt{U} - \mt{V} = (\mt{u}_r-1)_r|(n \!-\! 1)+  \mt{u}_{r-1}| \cdots |(n \!-\! 1)+\mt{u}_{s+1}|(n \!-\! 1)+\mt{u}_s -\mt{v}_s| \cdots |(n \!-\! 1) \!+\! \mt{u}_k \!-\! \mt{v}_k| \cdots.\]
	Then $\mt{U} - \mt{V}=0$ holds when $r-s=1$, $\mt{u}_r=1$ and for all $i < r$, $\mt{u}_i = 0$ and $\mt{v}_i = n-1$. Then we have
	\[\mt{U}=(1)_r|0 |0|\cdots \hbox{~~and~~} \mt{V}=(n-1)_{r-1}|n-1|n-1|\cdots,\]
	which from \eqref{gfin} illustrates $\mt{U} = \mt{V}$, a contradiction. Once again this indicates that there exists at least one $k \leq s$ such that $(n \!-\! 1) \!+\! \mt{u}_k \!-\! \mt{v}_k \geq 1$ implying $\mt{U} > \mt{V}$. It is then obvious that $\mt{U}=\mt{V}$ only when $r=s$ and for all $i \leq r$, $\mt{u}_i=\mt{v}_i$.
\end{proof} 
\noindent \textbf{Equivalence to Dedekind:} Consider $\mc{I}$ given by \eqref{ir}. Let $L$ be set of all non-zero rationals less than or equal to every element of $\{\mc{U}_t \}$. Then while the `equal to' implies all distinct elements of $\{\mc{U}_t \} \in L$, ensuring $L \neq \emptyset$, the `less than' will ensure all non-zero rationals to the left of $\mc{I}$ belongs to $L$. Similarly, let $R$ be the set of all non-zero rationals greater than or equal to every element of $\{\mc{O}_t \}$. Then while the `equal to' implies all distinct elements of $\{\mc{O}_t \} \in R$ ensuring $R \neq \emptyset$, the `greater than' will ensure all non-zero rationals to the right of $\mc{I}$ belongs to $R$. Hence,\\
(i) $L,~R \subset \Q_{\geq 0}$ are non-empty,\\
(ii) $L \cap R = \emptyset$ and $L \cup R = \Q_{\geq 0}$,\\
(iii) $l \in L,~r \in R \Rightarrow l < r$,\\
(iv) Distinct elements of $\{\mc{U}_t \} \in L$ ensures that for every $l \in L$ there exists a $l' \in  L$ such that $l' > l$,\\
(v) Distinct elements of $\{\mc{O}_t \} \in R$ ensures that for every $r \in R$ there exists a $r' \in R$ such that $r' < r$.\\
These conditions imply that $L$ has no least upper bound and $R$ has no greatest lower bound. Then the Dedekind-cut\cite{EDB} is the partition $(L,R)$ with the cut representing the irrational $\mc{I}$.\\

\noindent \textbf{Equivalence to Cauchy:} Again, consider $\mc{I}$ given by \eqref{ir}. Then for any $\delta>0$, from \eqref{ine} there exists a $t \in \N$ such that $\mc{I}-\mc{U}_t \leq \sigma_t < \delta$ and $\mc{O}_t-\mc{I} \leq \sigma_t < \delta$. Then for all $i,j \geq t$ we have $|\mc{U}_i-\mc{U}_j| < \delta$ and  $|\mc{O}_i-\mc{O}_j| < \delta$, implying $\{\mc{U}_t \}$ and $\{\mc{O}_t \}$ are Cauchy-sequences\cite{EDB} of rationals. Further, \eqref{cs} implies that  $\mc{I}$ is the limit value of both sequences $\{\mc{U}_t \}$ and $\{\mc{O}_t \}$. However, both sequences $\{\mc{U}_t \}$ and $\{\mc{O}_t \}$ are not convergent in $\Q_{\geq 0}$ since the limit value $\mc{I} \not \in \Q_{\geq 0}$.\\

\noindent \textbf{Acknowledgment:} I express my sincere gratitude to Prof. A. Sankaranarayanan, University of Hyderabad, India and Prof. V. Vetrivel, IIT Madras, India for their valuable comments on the manuscript. I am truly grateful for the insightful discussions and suggestions provided by Mr. M. A. Prasad.

\clearpage
\end{document}